\documentclass[11pt,reqno]{amsart}
\usepackage[T1]{fontenc}
\usepackage{lmodern,amsmath,amssymb,mathtools,microtype}
\usepackage[letterpaper,textwidth=6.1in,textheight=8.82in,centering]{geometry}
\usepackage[hidelinks,bookmarksnumbered,pdfauthor={Wenbiao Liu and Han Yuan},pdftitle={S-Equivalent Seifert Forms with No Common Knot}]{hyperref}
\newtheorem{theorem}{Theorem}[section]
\newtheorem{lemma}[theorem]{Lemma}
\newtheorem{corollary}[theorem]{Corollary}
\newtheorem{proposition}[theorem]{Proposition}
\newtheorem*{knownresult}{Theorem}
\theoremstyle{definition}
\newtheorem{question}[theorem]{Question}
\theoremstyle{remark}
\newtheorem*{remark}{Remark}
\newcommand{\Z}{\mathbb Z}
\newcommand{\Q}{\mathbb Q}
\newcommand{\DOI}[1]{\href{https://doi.org/#1}{\nolinkurl{#1}}}
\newcommand{\arxivref}[1]{\href{https://arxiv.org/abs/#1}{arXiv:#1}}
\title[Seifert forms with no common knot]{S-Equivalent Seifert Forms with No Common Knot}
\author{Wenbiao Liu}
\address[Wenbiao Liu]{East China Normal University}
\email{\href{mailto:52300155012@stu.ecnu.edu.cn}{52300155012@stu.ecnu.edu.cn}}
\author{Han Yuan}
\address[Han Yuan]{Sun Yat-sen University}
\email{\href{mailto:yuanh76@mail2.sysu.edu.cn}{yuanh76@mail2.sysu.edu.cn}}
\date{}
\begin{document}
\begin{abstract}
We construct two $S$-equivalent Seifert forms of rank two that cannot be realized by Seifert surfaces of the same knot, answering a question of Livingston. By comparing Kakimizu distance with the number of steps in the Gauss composition criterion for $S$-equivalence, we obtain such pairs for infinitely many distinct Alexander polynomials.
\end{abstract}
\maketitle
\raggedbottom
\markboth{Seifert forms with no common knot}{Seifert forms with no common knot}

\section{Introduction}

A \emph{Seifert form} on a free abelian group $H$ of finite rank $r$ is
an integral bilinear pairing $V\colon H\times H\to\Z$ whose alternating
part $(x,y)\mapsto V(x,y)-V(y,x)$ is unimodular. In an integral basis
$e_1,\ldots,e_r$ of $H$, the \emph{Seifert matrix} of $V$ is
$M=(M_{ij})$, where $M_{ij}=V(e_i,e_j)$. Conversely, an integral
$r\times r$ matrix $M$ with $\det(M-M^T)=\pm1$ defines a Seifert form
on $\Z^r$ by $(x,y)\mapsto x^TMy$, with $x,y$ written as column
vectors. Two such matrices $M$ and $M'$ define isomorphic forms
precisely when $M'=P^TMP$ for an integral change of basis
$P\in\mathrm{GL}_r(\Z)$.

Let $F$ be a connected, oriented Seifert surface for a knot $K\subset S^3$.
For oriented cycles $\alpha,\beta$ on $F$, its Seifert form $V_F$ on
$H_1(F;\Z)$ is given by the linking number
\[
       V_F([\alpha],[\beta])=\operatorname{lk}(\alpha,\beta^+),
\]
where $\beta^+$ is a push-off of $\beta$ in the positive normal direction.
Up to sign, the alternating part of $V_F$ is the intersection pairing
on $F$, which is unimodular because $F$ has one boundary component.

The surface $F$ \emph{realizes} the prescribed form $(H,V)$ if there
is an isomorphism $\phi\colon H\to H_1(F;\Z)$ such that
$V_F(\phi x,\phi y)=V(x,y)$ for all $x,y\in H$. Equivalently, for the
chosen basis $e_1,\ldots,e_r$ of $H$, there must be an integral basis
$f_1,\ldots,f_r$ of $H_1(F;\Z)$ with
\[
               V_F(f_i,f_j)=V(e_i,e_j)=M_{ij}
               \qquad (1\le i,j\le r).
\]
Since the rank of $H_1(F;\Z)$ is twice the genus of $F$, a rank-two
form can be realized only on a genus-one surface.

Every Seifert form occurs on a Seifert surface for some knot in $S^3$
\cite{kthree}. For a fixed oriented knot,
the Seifert matrices of any two of its Seifert surfaces are
$S$-equivalent \cite{afmw}. This means that one matrix
can be obtained from the other by a sequence of integral changes of
basis and elementary enlargements or reductions \cite{trotter}.
Livingston asked for a converse.

\begin{question}[Livingston {\cite{kthree}}]\label{q:livingston}
Given two $S$-equivalent Seifert forms, does there exist an oriented knot
in $S^3$ bounding two Seifert surfaces that realize the respective forms?
\end{question}

The knot may depend on the pair, and the surfaces may intersect.
Aka, Feller, Miller and Wieser pose the same question in genus one
and characterize the pairs realized by surfaces with the same oriented
boundary and disjoint interiors \cite{afmw}.
Their calculation at discriminant $-71$ and their arithmetic criterion
together show that the two forms in their example are $S$-equivalent
\cite{afmw}. By their disjointness criterion, if a knot
realizes both forms, the realizing surfaces must meet in their interiors.
Their example leaves open whether such a knot exists.

Wang and Liu prove a positive result for $S$-equivalent matrices
in their genus-one band presentation. If the matrices differ only in
the $(1,1)$-entry and their off-diagonal entries sum to $1$ or $3$,
then some knot realizes both \cite{wl}.
Our first theorem answers Question~\ref{q:livingston} in the negative
with a pair of discriminant $-151$.

\begin{theorem}\label{thm:explicit}
The matrices
\[
 V_0=\begin{pmatrix}1&1\\0&38\end{pmatrix}
 \qquad\text{and}\qquad
 V_1=\begin{pmatrix}2&1\\0&19\end{pmatrix}
\]
are individually realizable and $S$-equivalent. No knot in $S^3$
bounds two Seifert surfaces with respective matrices $V_0$ and $V_1$.
\end{theorem}

In particular, no knot realizes the entire $S$-equivalence class of
$V_0$. This answers Livingston's surjectivity question \cite{kthree}. The same failure occurs for infinitely many distinct
Alexander polynomials.

\begin{theorem}\label{thm:family}
Let $q>512$ be prime and put $m=2q$. There is a unique even integer
$0\le u<64$ such that $u^2+u+m\equiv0\pmod{64}$. Set
$c=(u^2+u+m)/64$. The matrices
\[
 V=\begin{pmatrix}1&1\\0&m\end{pmatrix}
 \qquad\text{and}\qquad
 V'=\begin{pmatrix}64&u+1\\u&c\end{pmatrix}
\]
are individually realizable and $S$-equivalent, and no knot realizes
both. Their Alexander polynomial is $m(t-1)^2+t$. Distinct primes give
distinct polynomials up to multiplication by a Laurent unit.
\end{theorem}

We also obtain a bound for the Kakimizu graph, whose vertices are
proper isotopy classes of minimal-genus Seifert surfaces in the knot
exterior. Two distinct vertices are adjacent if they have disjoint
representatives. If a genus-one knot has Alexander polynomial of span
two and none of its zeros is a root of unity, the graph has diameter
at most two (Theorem~\ref{thm:diameter}).

Section~\ref{sec:position} studies intersection circles on genus-one
Seifert surfaces. Section~\ref{sec:cover} uses the infinite cyclic cover
to bound the diameter of the Kakimizu graph under a hypothesis on the
Alexander polynomial. Section~\ref{sec:arithmetic} compares Kakimizu
distance with arithmetic distance and gives a necessary condition for
common realization. Section~\ref{sec:examples} proves
Theorem~\ref{thm:explicit} and shows that common realization is not
transitive. Section~\ref{sec:family} constructs pairs at every prescribed
arithmetic distance $n\ge3$ and deduces Theorem~\ref{thm:family}.

\section{Intersection circles on genus-one surfaces}\label{sec:position}

Let \(N(K)\) be a closed tubular neighborhood of \(K\) and let
\(E=S^3\setminus\operatorname{int}N(K)\) be its exterior. A Seifert
surface in \(E\) has a preferred longitude as boundary. Throughout,
proper isotopy allows this longitude to move on \(\partial E\).
For minimal-genus Seifert surfaces in atoroidal knot exteriors, Sakuma
and Shackleton eliminate inessential and peripheral intersection circles
\cite{ss}. We adapt their annulus argument to genus-one knots by using
linking number with \(K\) to determine the slope of a peripheral circle.

\begin{lemma}\label{lem:position}
Let \(F\) and \(G\) be minimal-genus Seifert surfaces in the exterior of
a genus-one knot. There is a surface \(G'\) properly isotopic to \(G\)
such that \(\partial F\cap\partial G'=\varnothing\) and \(F\) meets \(G'\)
transversely in a possibly empty union of circles, each nonseparating
on both surfaces.
\end{lemma}

Fix \(F\). Isotope \(G\) in a boundary collar to make the boundaries
disjoint, then perturb its interior to be transverse to \(F\). Among
such representatives in the proper isotopy class of \(G\), choose one
with the fewest intersection circles. We use this pair in the next
three lemmas. A circle on either surface is called \emph{peripheral}
if it cobounds an annulus with the boundary of that surface.

\begin{lemma}[Disk-bounding circles]\label{lem:disk-circles}
No circle of \(F\cap G\) bounds a disk on either surface.
\end{lemma}

\begin{proof}
Both surfaces are incompressible. A compression of either once-punctured
torus would produce a disk component bounded by a longitude of \(K\).
Extending this disk to \(K\) would contradict \(g(K)=1\).

Suppose a circle of \(F\cap G\) bounds a disk on \(F\), and choose an
innermost such disk \(D\). Its interior misses \(G\), so incompressibility
gives a disk \(D'\subset G\) with \(\partial D'=\partial D\).
By Alexander's theorem \cite{hatcher}, the sphere \(D\cup D'\), with
its seam rounded, bounds a ball on the side disjoint from \(N(K)\).
The rest of \(G\) lies outside this ball, since it is connected and
reaches \(\partial E\). Isotope \(D'\) across the ball and slightly
past \(D\) to the side of \(F\) containing the adjacent collar of
\(G\setminus D'\). This removes \(\partial D\) and introduces no new
intersection circle, contrary to minimality. Finally, an innermost
disk on \(G\) would, by incompressibility of \(F\), give a circle
bounding a disk on \(F\), which we have just excluded.
\end{proof}

\begin{lemma}[Boundary annuli]\label{lem:paired-annuli}
If some intersection circle is peripheral on either surface, there is
a circle \(\alpha\) that cobounds an annulus \(B\subset F\) with
\(\partial F\) and an annulus \(B'\subset G\) with \(\partial G\),
with \(B\cap G=\alpha\).
\end{lemma}

\begin{proof}
Suppose first that \(F\) has a peripheral intersection circle. Choose
one, \(\alpha\), whose boundary annulus \(B\) is minimal under
inclusion. By Lemma~\ref{lem:disk-circles}, any intersection circle
in its interior would be essential in \(B\) and would cut off a
smaller boundary annulus. Hence \(B\cap G=\alpha\).

In zero surgery on \(K\), cap \(F\) and \(G\) by disjoint meridian
disks \(D_F,D_G\) of the filling solid torus. The capped torus \(G\cup D_G\) meets the filling
core algebraically once. If \(\alpha\) were nonseparating on \(G\),
it would be essential on this torus, and the disk \(B\cup D_F\)
would compress the torus to a sphere. Compression preserves the
homology class, since the two cycles differ by the boundary of a thickening
of the compressing disk. The sphere would still meet the core
algebraically once and hence be nonseparating. By Gabai's zero-surgery theorem
\cite{gabai}, the least genus of a connected, closed, orientable
nonseparating surface in this manifold is \(g(K)=1\). This excludes
the sphere. Thus \(\alpha\) separates \(G\). Since it does not bound a
disk on this once-punctured torus, it cuts off the required annulus \(B'\).

If a peripheral circle is initially given on \(G\), apply the same
argument with the surfaces interchanged to obtain a peripheral circle
on \(F\). The choice just made on \(F\) then gives \(B\cap G=\alpha\).
\end{proof}

\begin{lemma}[The solid torus between the annuli]\label{lem:annulus-region}
Let \(\alpha,B,B'\) be as in Lemma~\ref{lem:paired-annuli}, and put
\(H=\overline{G\setminus B'}\). There is a solid torus \(W_0\subset E\)
with \(H\cap W_0=\alpha\) and \(\partial W_0=B\cup B'\cup C\), where
\(C\subset\partial E\) is an annulus. There are product coordinates \(W_0=S^1\times\Delta\) in which
\(\Delta\) is a triangle and \(B',B,C\) are the products of \(S^1\)
with its three edges.
\end{lemma}

\begin{proof}
In zero-framed coordinates on \(N(K)=S^1\times D^2\), straighten the
two boundary longitudes to constant meridional angles. Extend \(B\)
and \(B'\) radially to \(K\). The extended annuli meet precisely along
\(K\) and \(\alpha\). Their union \(P\) is a closed, connected, locally
flat surface in \(S^3\), hence orientable. Its Euler characteristic is
zero, so \(P\) is a torus. Its two seams are parallel essential circles.

Rounding the seams gives a smooth torus ambiently isotopic to \(P\).
By Alexander's torus theorem \cite{torus}, \(P\) therefore bounds a
solid torus \(W\) on at least one side. Let \(J\) be its core, and write
\(p\lambda+q\mu\) for the common unoriented slope of the seams in the
basis given by the preferred longitude \(\lambda\) and meridian \(\mu\) of \(J\). Push \(\alpha\) slightly
into \(W\) and \(K\) slightly out of \(W\). The first curve represents
\(\pm p[J]\) in \(W\), and the second has linking number of absolute
value \(|q|\) with \(J\). Since \(\partial H=\alpha\) and \(H\) is disjoint from \(K\),
bilinearity of linking gives
\[
                 |pq|=|\operatorname{lk}(\alpha,K)|=0 .
\]
If \(p=0\), the primitive slope is meridional and \(K\) bounds a disk
in \(W\), contrary to \(g(K)=1\). Hence \(q=0\) and \(|p|=1\).
The connected interior of \(H\) misses \(P\), since \(B\cap G=\alpha\).
It cannot lie in \(W\), since its boundary represents a generator
of \(H_1(W;\Z)\).
Thus \(H\cap W=\alpha\).

Set \(W_0=W\cap E\). In each meridian disk of \(N(K)\), the two radial
segments bound a sector on the \(W\)-side. These sectors form
\(S^1\times\Omega\), attached to \(W_0\) along \(C=S^1\times I\),
where \(I\) is the outer arc of \(\Omega\). Identifying \(\Omega\)
with a rectangle having \(I\) as one edge shows that this attachment
adds a collar along \(C\). Thus \(W_0\) is a solid torus with boundary \(B\cup B'\cup C\),
and its inclusion into \(W\) induces an isomorphism on first homology.
The three boundary seams are parallel to \(\alpha\) and represent
generators of \(H_1(W_0;\Z)\). A twist about a meridian disk, repeated
if necessary, takes their common slope to a product longitude.
Straighten the three longitudes simultaneously on the boundary and
extend this isotopy across a collar. In the resulting product
coordinates the three annuli lie over the edges of \(\Delta\).
\end{proof}

\begin{proof}[Proof of Lemma~\ref{lem:position}]
By Lemma~\ref{lem:disk-circles} it suffices to exclude peripheral
circles. If one exists, take \(B,B',H,W_0\) as in
Lemmas~\ref{lem:paired-annuli} and~\ref{lem:annulus-region}. Label
the vertices of \(\Delta\) so that \(B',B,C\) lie over \([v,a]\),
\([v,b]\), \([a,b]\), respectively. As \(z\) moves from \(a\) to \(b\)
along \([a,b]\), the surfaces
\[
                         H\cup\bigl(S^1\times[v,z]\bigr)
\]
give a proper isotopy from \(G\) to \(H\cup B\). Indeed, each moving
annulus meets \(H\) only in \(\alpha=S^1\times\{v\}\), and its free
boundary slides in \(C\). The annulus may cross \(F\) during this isotopy.

Along \(\alpha\), the adjacent collar of \(H\) lies on one side of
\(F\). In a bicollar of \(F\) that is a product at \(\partial E\),
push \(B\) slightly to that side, moving its free boundary along
\(\partial E\). Extend the push over the collar of \(H\), taper it to
zero there, and round the corner. Outside this collar its support can be taken disjoint from \(H\) by
compactness. Only the old intersection
circles in \(\operatorname{int}H\) remain, and \(\alpha\) has disappeared.
This contradicts minimality. Every remaining circle is essential and
nonperipheral on both once-punctured tori, hence nonseparating on both.
\end{proof}

\section{The infinite cyclic cover and Kakimizu distance}\label{sec:cover}

Let \(p:\widetilde E\to E\) be the infinite cyclic cover determined by
linking number with \(K\), and put \(A=H_1(\widetilde E;\mathbb Q)\).
The span of a Laurent polynomial is the difference of its extreme
exponents with nonzero coefficient. We use the following form of the
Seifert-matrix presentation. Let \(S\) be a genus-\(g\) Seifert surface
of an oriented knot, \(V\) its matrix, and \(\Lambda=\Z[t,t^{-1}]\).
In the Alexander-dual basis for the complement cut open along \(S\),
the Alexander module has presentation
\[
        H_1(\widetilde E;\Z)\ \cong\
        \Lambda^{2g}\big/(tV-V^T)\Lambda^{2g}
\]
with a compatible choice of deck generator
\cite{fp}. In particular \(\det(tV-V^T)\) represents
\(\Delta_K(t)\) up to a Laurent unit. To compare intersection
circles on different lifts \(S_i\) of \(S\), we use the homomorphisms
\(H_1(S_i;\Q)\to A\) induced by inclusion.

\begin{lemma}\label{lem:cover}
Let \(V\) be the Seifert matrix of a genus-\(g\) Seifert surface \(S\)
for \(K\) in a chosen basis. Each component \(S_i\) of \(p^{-1}(S)\)
projects homeomorphically onto \(S\). If \(\operatorname{span}\Delta_K=2g\),
inclusion induces an isomorphism \(H_1(S_i;\Q)\to A\) for every \(i\).
In this case there is a deck generator \(T\) for which \(T_*\) has
matrix \(V^{-1}V^T\) in the basis of \(A\) obtained by lifting the
chosen basis to \(S_0\) and applying this isomorphism.
\end{lemma}

\begin{proof}
The linking-number homomorphism is given by algebraic intersection
with \(S\). It vanishes on loops in \(S\), since they can be pushed
off the surface. Thus each lift of \(S\) projects homeomorphically
onto \(S\). Cutting \(E\) along \(S\) gives a connected block \(M\), since a meridian intersects \(S\) once. Denote by \(i_+\) and \(i_-\) the
maps on first homology induced by its positive and negative faces.

Extend \(S\) radially across \(N(K)\) to a surface with boundary \(K\).
The union of \(N(K)\) and a bicollar of \(S\) in \(E\), with corners
rounded, is a regular neighborhood of this extended surface. Its exterior
is \(M\) up to boundary collars. Alexander duality
identifies \(H_1(M;\Z)\) with \(\operatorname{Hom}(H_1(S;\Z),\Z)\)
by sending \(z\) to the functional \(a\mapsto\operatorname{lk}(a,z)\).
Use the basis dual to the chosen basis \(a_1,\ldots,a_{2g}\) of
\(H_1(S;\Z)\). The \(jk\)-entry of \(i_+\) is
\(\operatorname{lk}(a_j,a_k^+)=V_{jk}\). Moving both curves through
the bicollar and using symmetry of linking gives
\(\operatorname{lk}(a_j,a_k^-)=\operatorname{lk}(a_k,a_j^+)=V_{kj}\).
Thus \(i_+\) and \(i_-\) have matrices \(V\) and \(V^T\), respectively.
The coefficients of \(t^{2g}\) and \(t^0\) in \(\det(tV-V^T)\) are
both \(\det V\). Thus \(\operatorname{span}\Delta_K=2g\) implies that
\(\det V\ne0\) and both face maps are isomorphisms over \(\Q\), as in
Goda and Sakasai's criterion \cite{gs}.

To identify the inclusion of a specified lift, stack copies \(M_j\)
of \(M\), gluing the negative face of \(M_j\) to the positive face of
\(M_{j+1}\). A loop changes the block index by its intersection number
with \(S\), up to sign, so this stack is \(\widetilde E\).
Take \(T(M_j)=M_{j+1}\) and write \(S_j\) for the positive face of
\(M_j\). With \(R=\Q[t,t^{-1}]\) and \(t\) acting by \(T_*\), the
Mayer--Vietoris sequence of the stack has the segment
\[
 H_1(S;\Q)\otimes R \xrightarrow{\,t i_+-i_-\,}
 H_1(M;\Q)\otimes R \longrightarrow A
 \longrightarrow H_0(S;\Q)\otimes R
 \xrightarrow{\,t-1\,} H_0(M;\Q)\otimes R .
\]
Here summands indexed by \(j\) come from the \(j\)th translate. The
constant summand of \(H_1(M;\Q)\otimes R\) maps to \(A\) by inclusion
of \(M_0\).
One obtains this sequence by taking the direct limit of the
Mayer--Vietoris sequences for finite intervals of blocks. Each
singular chain meets only finitely many blocks. Since \(S\) and \(M\)
are connected, the last map is injective.

Set \(B=V^TV^{-1}\). The image of \(tV-V^T=(tI-B)V\) is the image of
\(tI-B\) over \(R\). In the resulting quotient, \(tw=Bw\) for every
constant vector \(w\), and \(B\) is invertible over \(\Q\). Thus
\(\sum_j t^j w_j\mapsto\sum_j B^j w_j\) identifies the quotient with
\(\Q^{2g}\), with inverse given by constant vectors. In particular the
actual inclusion \(H_1(M_0;\Q)\to A\) is an isomorphism. The inclusion
of \(S_0\) factors through the positive face map \(V\), also an
isomorphism. Translation gives the result for every \(S_j\). In the
basis coming from \(S_0\), the action of \(T_*\) is
\(V^{-1}BV=V^{-1}V^T\).

\end{proof}

The Kakimizu graph of \(K\) has a vertex for each proper isotopy class
of connected minimal-genus Seifert surfaces in \(E\). Two distinct
vertices are joined when they have disjoint representatives. Write
\(d_K\) for edge-path distance. 

We use Kakimizu's distance formula \cite{kakimizu} in the open-block
form of Przytycki and Schultens \cite{ps}.
For a knot and its connected spanning surfaces, this gives the
edge-path distance in the disjointness graph just defined
\cite{ss}.
For vertices \([F],[G]\) of a nontrivial knot, take representatives
\(F'\in[F]\) and \(G'\in[G]\). In the linking-number cover,
fix a component \(U\) of the complement of all lifts of \(F'\) and
index the components of the complement of the \(G'\)-lifts by
\(D_j=T^jD_0\). Put \(I(F',G')=\{j:U\cap D_j\ne\varnothing\}\).
The closure of \(U\) is compact, the closed \(G'\)-blocks are locally
finite, and the \(G'\)-lifts have empty interior. Hence \(I(F',G')\)
is finite and nonempty. The distance is
\begin{equation}\label{eq:kakimizu}
 d_K([F],[G])=\min_{\substack{F'\in[F]\\G'\in[G]}}
       \bigl(\max I(F',G')-\min I(F',G')\bigr).
\end{equation}
Here and below an open block is open relative to \(\widetilde E\).
Changing the fixed block translates the indices. Interchanging the
surfaces reflects them up to translation, since
\(U\cap T^jD_0\ne\varnothing\) exactly when
\(T^{-j}U\cap D_0\ne\varnothing\). For transverse surfaces with
disjoint boundaries the same indices are obtained using closed blocks.
Indeed, at a point of intersection of two faces the two local sheets
cut out four open sectors. At a point on just one face, a small push
into the chosen block suffices. The same observation uses half-balls
on \(\partial\widetilde E\), where the faces have disjoint boundaries.

We check the hypotheses of the open-block formula. As in the proof of
Lemma~\ref{lem:disk-circles}, every embedded sphere in \(E\) bounds a ball
in \(E\). A compressing disk for \(\partial E\) would have longitude
slope, since its boundary is null-homologous in \(E\). Extending the
disk to \(K\) would give a spanning disk for this nontrivial knot.
Thus \(E\) is irreducible and boundary-irreducible.

The longitude is nonseparating on \(\partial E\). Since \(H_2(E;\Z)=0\),
the boundary map on \(H_2(E,\partial E;\Z)\) is injective, so the
oriented longitude determines the relative spanning class. Among
spanning surfaces whose oriented boundary is isotopic to this longitude,
a minimal-genus Seifert surface minimizes Thurston complexity. Indeed,
the component carrying the longitude has genus at least \(g(K)\), and
any closed components contribute nonnegative complexity.

For atoroidal genus-one knots, Sakuma and Shackleton give a diameter
bound of two and show that two minimal-genus surfaces can be positioned
to meet in at most two circles. In their proof, the intersection circles
control how many translates a lift meets
\cite{ss}. For a hyperbolic genus-one knot,
Valdez-S\'anchez shows that the Kakimizu complex is a simplex or the
union of two simplices of the same dimension along a common facet \cite{valdez}.
The following diameter bound assumes only conditions on the genus and
the Alexander polynomial.

\begin{theorem}\label{thm:diameter}
If \(g(K)=1\), \(\operatorname{span}\Delta_K=2\), and no zero of
\(\Delta_K\) is a root of unity, the Kakimizu graph of \(K\) has
diameter at most two.
\end{theorem}

\begin{proof}
Choose any minimal-genus surfaces \(F,G\). By Lemma~\ref{lem:cover}
the characteristic polynomial of \(T_*\) on \(A\) is
\(\chi(t)=\det(tV-V^T)/\det V\), using a Seifert matrix of \(F\).
For every nonzero integer \(k\), \(\chi\) and
\(t^{2|k|}-1\) are coprime. A B\'ezout identity and Cayley--Hamilton
therefore show that \(T_*^{2|k|}-I\) is invertible. In particular,
\(T_*^k v=\pm v\) forces \(v=0\).

Use the representatives from Lemma~\ref{lem:position}. Disjoint
representatives give distance at most one, so assume \(F\cap G\ne
\varnothing\). Disjoint nonseparating circles on a once-punctured
torus are parallel. Cutting along one yields a pair of pants in
which the other is peripheral, and its being nonseparating excludes
the original boundary. Their oriented classes agree up to sign and
are nonzero, as each circle admits a dual curve meeting it once.

Suppose one lift \(G_0\) meets two distinct lifts \(F_i,F_j\), and
choose an oriented intersection circle \(\alpha\) on the first and
\(\beta\) on the second. Each is a full lift of a circle below.
On \(G_0\) one has \([\beta]=\varepsilon[\alpha]\),
\(\varepsilon=\pm1\). Since \(p|_{G_0}\) is injective, their projections
are distinct disjoint circles on \(F\), and
\([p\beta]=\eta[p\alpha]\) there for a second sign \(\eta\).
Let \(v\in A\) be the image of \([p\alpha]\in H_1(F;\Q)\) under
the lift to \(F_0\) followed by inclusion. This class is nonzero by
Lemma~\ref{lem:cover}.
Computing through the two \(F\)-lifts gives
\([\alpha]_A=T_*^i v\) and \([\beta]_A=\eta T_*^j v\). Computing through
\(G_0\) gives \([\beta]_A=\varepsilon[\alpha]_A\).
Hence \(T_*^{j-i}v=\varepsilon\eta v\), a contradiction.

Choose the indices with \(F_0\cap G_0\ne\varnothing\), and translate
both families by \(T\). The preceding argument and deck translation show that each \(G_j\)
meets precisely one \(F\)-lift, namely \(F_j\). Write \(U_j\) for the open block between \(F_j,F_{j+1}\)
and \(D_j\) for the open block between \(G_j,G_{j+1}\), always taking
openness relative to \(\widetilde E\). Both surfaces define the linking
number homomorphism, so one choice of deck generator orders both block
chains. Deleting a face separates its chain into the lower and upper
half-chains. In particular the connected surface \(G_j\) meets \(F_j\) and misses the separating
faces \(F_{j-1},F_{j+1}\), so
\[
 G_j\subset U_{j-1}\cup F_j\cup U_j.
\]
Only \(G_0\) and \(G_1\) can meet \(U_0\).

Set \(I=\{k:U_0\cap D_k\ne\varnothing\}\), a nonempty set since the
locally finite union of \(G\)-lifts has empty interior.
If \(k<\ell\) belong to \(I\), join points of \(U_0\cap D_k\) and
\(U_0\cap D_\ell\) by a path in the connected open block \(U_0\).
The faces \(G_{k+1},\ldots,G_\ell\) each separate its endpoints.
It must encounter all \(\ell-k\) of them, so \(\ell-k\le2\).
Thus \(\max I-\min I\le2\).

Kakimizu's formula \eqref{eq:kakimizu} now gives
\(d_K([F],[G])\le\max I-\min I\le2\).
\end{proof}

\section{Arithmetic distance and common realization}\label{sec:arithmetic}

For a Seifert matrix \(V\), an elementary enlargement adjoins two
generators \(x,y\). The restriction to the original group is \(V\). 
The generator \(y\) has square zero and pairs trivially with that group
in both orders. Of the two entries pairing \(x\) with \(y\), one is
\(1\) and the other is \(0\). The remaining new entries are arbitrary.
Together with their inverses and integral changes of basis,
these enlargements generate \(S\)-equivalence \cite{trotter}.

For a genus-one surface $F$, choose a basis of $H_1(F;\mathbb Z)$ in
which its Seifert matrix $V$ satisfies $V-V^T=J=\left(\begin{smallmatrix}0&1\\-1&0\end{smallmatrix}\right)$.
Write $[a,b,c]$ for the proper equivalence class of $ax^2+bxy+cy^2$,
where proper equivalence is change of variables by $\mathrm{SL}_2(\mathbb Z)$.
The quadratic form $z\mapsto z^TVz$ determines the pairing in this basis by
\begin{equation}\label{eq:recoverpairing}
 V=\begin{pmatrix}a&(b+1)/2\\(b-1)/2&c\end{pmatrix},
 \qquad D=b^2-4ac=1-4\det V .
\end{equation}
The off-diagonal entries of \(V\) differ by one, so their sum \(b\)
is odd. Our choice of \(J\) agrees with the convention
\(\theta_F=V_F-V_F^T\) of Aka, Feller, Miller and Wieser \cite{afmw}.
Since $P^TJP=(\det P)J$, changes between such bases are precisely the
proper substitutions. The resulting quadratic class $s_F$ thus determines
the integral isomorphism class of the Seifert pairing.

For $D=1-4m$, let $e=[1,1,m]$. We use Gauss composition of proper
classes at discriminant $D$, denoted by $*$. A primitive class, that is,
one with relatively prime coefficients, acts by composition on classes
of any fixed content (the greatest common divisor of the coefficients).
The identity is \(e\), and the inverse of a primitive class \([a,b,c]\)
is \([a,-b,c]\) \cite{afmw}. For \(D<0\) we include both
positive and negative definite forms. Call a multiplication
\begin{equation}\label{eq:squaremove}
       s\longmapsto [a,1,c]^2*s,\qquad a,c\in\mathbb Z,\quad ac=m,
\end{equation}
an arithmetic step. The factors $[a,1,c]$ are primitive. Interchanging
$a,c$ gives the inverse step, since the proper substitution
$(x,y)\mapsto(-y,x)$ takes $[c,1,a]$ to $[a,-1,c]$. Take the proper
classes of discriminant $D$ as vertices and join two distinct vertices
when one arithmetic step connects them. Write $d_{\rm arith}$ for
edge-path distance in each component.

\begin{knownresult}[Disjoint realization and $S$-equivalence
{\cite{afmw}}]
Let $s,s'$ be proper classes of integral binary quadratic forms of
discriminant $D=1-4m$. Consider their associated rank-two Seifert
forms from \eqref{eq:recoverpairing}.
\begin{enumerate}
\item There is an oriented knot bounding two genus-one Seifert surfaces
with disjoint interiors and respective classes $s,s'$ if and only if
$s'=[a,1,c]^2*s$ for some integers $a,c$ with $ac=m$.
\item The two Seifert forms are $S$-equivalent if and only if there is
a sequence $s=s_0,\ldots,s_k=s'$ of finite length such that, for each
$1\le i\le k$, $s_i$ is obtained from $s_{i-1}$ by one such multiplication.
\end{enumerate}
\end{knownresult}

The first criterion is due to Aka, Feller, Miller and Wieser. They
identify the second as a reformulation of results of Bandes \cite{afmw}.
For \(m\ne0\), they also deduce it from Miller's localization of
oriented ideal classes \cite{afmw,miller}. The endpoints may be
imprimitive. Each multiplier is primitive, so each step preserves the
content of the form to which it is applied. Taking
$(a,c)=(1,m)$ gives the identity multiplier, so the first criterion
also realizes a pair $(s,s)$. In a chain in the second criterion the
knot realizing one step may depend on that step.

\begin{lemma}\label{lem:edge}
For any two vertices of the Kakimizu graph of an oriented genus-one knot
$K$, one has $d_{\rm arith}(s_F,s_G)\leq d_K([F],[G])$.
\end{lemma}

\begin{proof}
A proper isotopy of a surface preserves the linking numbers of interior
basis curves with their positive push-offs. Thus \(s_F\) depends only on
\([F]\). For any genus-one Seifert matrix \(W\) of \(K\), the symmetrized
Alexander polynomial, normalized to take value one at \(t=1\), is
\(t^{-1}\det(tW-W^T)\). Its value at \(-1\) is \(1-4\det W\).
All vertices for \(K\) therefore give classes of the same discriminant.

Take disjoint representatives for the endpoints of an edge. In
zero-framed coordinates \(N(K)=S^1\times D^2\), straighten their
boundary longitudes to \(S^1\times\{z_0\}\) and \(S^1\times\{z_1\}\).
Extending the surfaces to \(K\) along the two radii preserves the
Seifert pairings and produces surfaces with the same oriented boundary
and disjoint interiors. The disjoint realization criterion \cite{afmw} shows that their
quadratic classes are equal or adjacent. The image of a path, after consecutive
repetitions are omitted, has length at most that of the original path.
\end{proof}

\begin{lemma}\label{lem:polynomial}
For a \(2\times2\) Seifert matrix of determinant \(m\), an Alexander
polynomial representative is
\begin{equation}\label{eq:deltam}
           \Delta_m(t)=m(t-1)^2+t .
\end{equation}
The polynomial \(\Delta_m\) has span two precisely when \(m\ne0\),
and it has a root of unity as a zero precisely when \(m=1\).
If \(m\ne0\), every surface realizing the matrix is a minimal-genus
Seifert surface for its boundary knot.
\end{lemma}

\begin{proof}
Write \(V\) for the matrix. In degrees zero and two the coefficients
of \(\det(tV-V^T)\) are both \(m\), and at \(t=1\) its value is
\(\det(V-V^T)=1\). This gives \eqref{eq:deltam}. At \(m=0\) the
polynomial is \(t\), of span zero. Otherwise its span is two and its
roots are reciprocal, with sum \(2-1/m\). If one root is a root of
unity, the sum is a rational algebraic integer in \([-2,2]\). For
\(m>1\) it is not integral, and for \(m<0\) it exceeds two. The
remaining value \(m=1\) gives \(t^2-t+1\), with primitive sixth
roots of unity as its zeros. A surface realizing \(V\) has genus one.
For \(m\ne0\) it is minimal, since a genus-\(g\) Seifert matrix gives
an Alexander polynomial of span at most \(2g\).
\end{proof}

\begin{proposition}\label{prop:obstruction}
Suppose two rank-two Seifert forms are realized by surfaces \(F,G\)
for the same oriented knot \(K\). Let \(m\) be their common determinant.
If \(m\notin\{0,1\}\), then
\[
              d_{\rm arith}(s_F,s_G)\ \leq\ d_K([F],[G])\ \leq\ 2 .
\]
If \(m=0\) or \(m=1\), then \(s_F=s_G\). In particular every such
pair has arithmetic distance at most two.
\end{proposition}

\begin{proof}
The normalized polynomial \(t^{-1}\Delta_m(t)\) depends only on \(K\),
so the two matrices have the same determinant. If \(m\notin\{0,1\}\),
Lemma~\ref{lem:polynomial} shows that \(F\) and \(G\) have minimal genus
and that \(\Delta_K\) satisfies the hypotheses of
Theorem~\ref{thm:diameter}. Lemma~\ref{lem:edge} gives the first
inequality and Theorem~\ref{thm:diameter} the second.

If \(m=0\), the discriminant is one, so the quadratic form has a
rational isotropic line. Extend a primitive integral vector on this
line to an oriented integral basis. In this basis the form is
\(bxy+cy^2\), with \(b^2=1\). Substituting \(x-(c/b)y\) for \(x\)
gives \(bxy\). If \(b=-1\), the substitution \((x,y)\mapsto(-y,x)\)
gives \(xy\). Thus there is only one proper class.

Finally, suppose \(m=1\). The two forms are \(S\)-equivalent because
they occur on one knot \cite{afmw}. By the finite-chain criterion it
suffices to show that every allowed multiplier is the identity.
Here \(ac=1\), so \(a=c=1\) or \(a=c=-1\).
Interchanging \(a,c\) takes \([a,1,c]\) to its inverse, so in either
case its square is the identity.
\end{proof}

\section{A pair at discriminant \texorpdfstring{$-151$}{-151}}\label{sec:examples}

Both constructions use $m=2q$ for an odd prime $q$. At discriminant
$D=1-8q$, write $e=[1,1,2q]$ and $C=[2,1,q]$.
We use the following form of Dirichlet composition
\cite{afmw}. Two proper classes of the same nonzero
discriminant whose contents are coprime admit representatives
$(r,b,sh)$ and $(s,b,rh)$ with $rs\ne0$. For any such pair the product
is given by
\begin{equation}\label{eq:concordant}
             [r,b,sh]*[s,b,rh]=[rs,b,h] .
\end{equation}
The resulting class is independent of the chosen representatives, and its
content is the product of the two input contents.
In particular, if a primitive class has representative \((r,b,rh)\),
then \([r,b,rh]^2=[r^2,b,h]\). The condition in the composition
law concerns the contents of the forms and allows the leading
coefficients to coincide. A proper change of variables stays at the
same vertex of the arithmetic graph.

\begin{lemma}\label{lem:moves}
For \(q\) an odd prime and \(D=1-8q\), the set of step multipliers
is \(\{e,C^2,C^{-2}\}\). For every \(k\ge0\) the closed ball of
integer radius \(k\) about \(e\) is \(\{C^{2j}:-k\le j\le k\}\).
\end{lemma}

\begin{proof}
For $ac=2q$ with $a,c>0$, the four possibilities $a=1,2,q,2q$
give $e,C,C^{-1},e$ before squaring. For either sign of the factors,
the shear $x\mapsto x-cy$ gives $[a,1,c]=[a,1-2ac,ac^2]$.
Squaring by \eqref{eq:concordant} yields
\[
                 [a,1,c]^2=[a^2,1-2ac,c^2].
\]
Replacing \((a,c)\) by \((-a,-c)\) leaves the right-hand side
unchanged \cite{afmw}. This accounts also for the negative
definite special classes.
Thus all step multipliers lie in the primitive positive definite group.
A product of at most $k$ of them is $C^{2j}$ for $|j|\le k$, and each
such power is reached in $|j|$ steps or fewer.
\end{proof}

\begin{proof}[Proof of Theorem~\ref{thm:explicit}]
Both matrices have alternating part $J$ and determinant $38=2\cdot19$.
Their classes are $e=[1,1,38]$ and $C=[2,1,19]$, of discriminant
$-151$. We compute a path from $e$ to $C$. On representatives, write
$L_k$ for the substitution $(x,y)\mapsto(x+ky,y)$ and $R$ for
$(x,y)\mapsto(-y,x)$. Both have determinant one.
Applying $L_1$ to $(2,-1,19)$ gives $(2,3,20)$, so
$A:=C^{-2}=[2,3,20]^2=[4,3,10]$ by \eqref{eq:concordant}.

Applying $L_2$ to $(4,3,10)$ gives $(4,19,32)$, whence
$A^2=[4,19,32]^2=[16,19,8]$. The changes of variables
\[
 (16,19,8)\xrightarrow{R}(8,-19,16)\xrightarrow{L_1}
 (8,-3,5)\xrightarrow{R}(5,3,8)
\]
give $A^2=[5,3,8]$. Composing with $A$ now gives
$A^3=[5,3,8]*[4,3,10]=[20,3,2]$. Applying $R$ and then $L_1$ to
$(20,3,2)$ gives $(2,-3,20)$ and $(2,1,19)$, so $A^3=C$.

Since $A=C^{-2}$ is an allowed multiplier, successive multiplications
by $A$ give the three steps from $e$ through $A$ and $A^2$ to $C$.
The finite-chain criterion of Section~\ref{sec:arithmetic} gives
$S$-equivalence. The disjoint realization criterion applied to
$(e,e)$ and $(C,C)$ realizes each matrix individually.

We next rule out a shorter path. A positive definite representative
$(a,b,c)$ with $|b|\le a\le c$ has minimum $a$ on
$\Z^2\setminus\{0\}$, since
\[
 ax^2+bxy+cy^2\ \geq\ a(x^2-|xy|+y^2)\ \geq\ a
\]
and equality holds at $(1,0)$. The minimum is a class invariant.
Lemma~\ref{lem:moves} gives $e,A^{\pm1},A^{\pm2}$ as the entire
radius-two ball. Representatives $(1,1,38),(4,\pm3,10),(5,\pm3,8)$
give minima $1,4,5$, respectively. The minimum of $C$ is $2$.
Hence $d_{\rm arith}(e,C)=3$, and Proposition~\ref{prop:obstruction}
excludes a common realizing knot.
\end{proof}

\begin{corollary}\label{cor:closure}
On proper classes of any fixed discriminant \(D\equiv1\pmod4\),
let $s\mathrel{\mathcal R}s'$ mean that some oriented knot realizes the
two associated forms. The transitive closure of $\mathcal R$ is
$S$-equivalence. At discriminant $-151$, $\mathcal R$ is not transitive.
\end{corollary}

\begin{proof}
Forms on a common knot are $S$-equivalent. Conversely, any two
$S$-equivalent classes can be joined by a finite arithmetic path,
and each consecutive pair admits a disjoint realization
\cite{afmw}. The identity multiplier also realizes a pair of equal classes.
This proves the assertion about the transitive closure for every such
\(D\), including square discriminants. For $D=-151$, the three edges of the path
$e,A,A^2,C$ all belong to $\mathcal R$, whereas Theorem~\ref{thm:explicit}
excludes $(e,C)$.
\end{proof}

In his discussion of uncoloured Seifert matrices, Moskovich describes
\(S\)-equivalence in terms of realization on a single knot
\cite{moskovich}. Theorem~\ref{thm:explicit} shows that algebraic
\(S\)-equivalence does not imply common realization of the prescribed
matrices. A related statement holds after enlargement. Suppose \(K_0\)
and \(K_1\) have Seifert surfaces with \(S\)-equivalent matrices
\(M_0\) and \(M_1\), respectively. Gee's reordering argument gives
integrally congruent enlargements of \(M_0\) and \(M_1\), realized
by adding tubes to the respective surfaces \cite{gee}.
For knots, Naik and Stanford show that \(S\)-equivalence is generated
by doubled-delta moves \cite{ns}.

\section{Pairs of prescribed arithmetic distance}\label{sec:family}

Aka, Feller, Miller and Wieser distinguish a square from the principal
class by the integers it represents \cite{afmw}. For \(a,c>0\), the
principal form \(x^2+xy+ac\,y^2\) takes either the value \(1\) or a value
at least \(ac\) on every primitive vector in \(\Z^2\). Here we use
represented integers to distinguish one class from every class within
\(n-1\) steps of the principal class. Formula~\eqref{eq:concordant}
also applies to nonfundamental discriminants.

\begin{proposition}\label{prop:length}
Let $n\ge3$ be an integer, set $B=4^n$, and let $q>B^2/8$ be prime. Put $m=2q$.
There is a unique even $u$ in $[0,B)$ with $B\mid u^2+u+m$. Put
$c=(u^2+u+m)/B$. The matrices
\[
     \begin{pmatrix}1&1\\0&m\end{pmatrix}
       \qquad\text{and}\qquad
     \begin{pmatrix}B&u+1\\u&c\end{pmatrix}
\]
have quadratic classes at arithmetic distance exactly $n$. The corresponding
Seifert forms are $S$-equivalent, and no knot realizes both.
\end{proposition}

\begin{proof}
Write $f(z)=z^2+z+m$. The even root $0\bmod 2$ has a unique lift
to a root modulo each successive power of two. Indeed, if
$2^k\mid f(w)$ with $k\ge1$, then
\[
     f(w+2^k)-f(w)=2^k(2w+1)+2^{2k}
                   \equiv 2^k \pmod {2^{k+1}} .
\]
Exactly one of $w,w+2^k$ lifts the root. This gives the asserted $u$
modulo $B=2^{2n}$. Both matrices have alternating part $J$ and
determinant $m$, since $Bc-u(u+1)=m$.

Put $N=f(u)$ and $b=2u+1$. For $0\le j\le 2n$ consider
\[
       Q_j(x,y)=2^j x^2+bxy+(N/2^j)y^2 .
\]
All \(Q_j\) are integral because \(2^{2n}\mid N\). Their common
discriminant \(b^2-4N=1-8q\) is negative and their leading coefficients
are positive, so the forms are positive definite. They are primitive
because \(b\) is odd and each leading coefficient is a power of two.
Substituting \(x+uy\) for \(x\) in \(x^2+xy+my^2\) gives \(Q_0\).
Substituting \(x+(u/2)y\) for \(x\) in \(2x^2+xy+qy^2\) gives \(Q_1\),
since \(u\) is even and \(m=2q\). Thus \([Q_0]=e\) and \([Q_1]=C\).
For nonnegative \(i,j\) with \(i+j\le 2n\), set
$h=N/2^{i+j}$. Then \eqref{eq:concordant} gives
\[
     [Q_i]*[Q_j]=[2^i,b,2^jh]*[2^j,b,2^ih]
                  =[2^{i+j},b,h]=[Q_{i+j}].
\]
Induction gives $[Q_j]=C^j$. The second matrix has quadratic form
$Q_{2n}$ by \eqref{eq:recoverpairing}. Multiplying $e$ by $C^2$
successively $n$ times reaches its class. This gives \(S\)-equivalence and the upper bound
\(d_{\rm arith}(e,[Q_{2n}])\le n\).

By Lemma~\ref{lem:moves}, every class within $n-1$ steps of $e$ is
$C^{2j}$ with $|j|\le n-1$. For \(j\ge0\), the form \(Q_{2j}\) represents \(4^j\) at \((1,0)\).
For \(j<0\), a representative of the inverse of \([Q_{2|j|}]\) has the
same leading coefficient and opposite middle coefficient. Consequently
each class in this ball represents a positive integer at most
\(4^{n-1}=B/4\). On the other hand,
\[
    Q_{2n}(x,y)
        =B\left(x+\frac{b}{2B}y\right)^2+\frac{8q-1}{4B}y^2 .
\]
As $B^2/8$ is an integer and $q>B^2/8$, we have $8q-1>B^2$.
For $y\ne0$ the second term alone exceeds $B/4$. For $y=0$ and
$x\ne0$ the value is at least $B$. Thus the target represents no
positive integer at most $B/4$. It lies outside the entire
radius-$(n-1)$ ball, proving equality of the distance with $n$.
Proposition~\ref{prop:obstruction} now excludes a common knot.
\end{proof}

\begin{proof}[Proof of Theorem~\ref{thm:family}]
Take $n=3$ in Proposition~\ref{prop:length}. Then $B=64$ and
$B^2/8=512$. Both forms are individually realizable
\cite{afmw}, and Lemma~\ref{lem:polynomial} gives their common Alexander
polynomial \(\Delta_{2q}\). Each \(\Delta_{2q}\) has least exponent
zero and value one at \(t=1\). If two such polynomials differ by a
unit \(\pm t^k\), their least exponents force \(k=0\), and their values
at \(t=1\) force the positive sign. Equality of their leading coefficients
\(2q\) then gives equality of the primes.
\end{proof}

For instance, $q=557$ and $n=3$ give $D=-4455=9^2(-55)$,
\(u=34\) and \(c=36\). For each fixed \(n\ge3\), infinitely many
primes satisfy the bound in Proposition~\ref{prop:length}. Thus pairs
at arithmetic distance \(n\) occur for infinitely many distinct
Alexander polynomials.

\begin{remark}
The obstructions in Theorems~\ref{thm:explicit} and~\ref{thm:family}
and Proposition~\ref{prop:length} also hold when the two boundary
orientations are chosen independently. Reversing the orientation of a surface exchanges the positive and
negative push-offs and transposes its pairing \cite{afmw}. Changing the sign of one basis vector then
restores the alternating part $J$ and changes the associated quadratic
class $[a,b,c]$ to $[a,-b,c]$, its inverse in these examples.
The first endpoint is $e=e^{-1}$ in both constructions, and inversion
preserves distance from $e$ since the set of step multipliers is
closed under inversion.
\end{remark}

\subsection*{AI declaration}
In preparing this paper, the authors used AI tools, including OpenAI
Codex, to help explore the problem, search for counterexamples, and
polish the text. The authors take full responsibility for the entire
content of the paper.

\end{document}